\documentclass{amsproc}
\usepackage{lmodern,needspace}
\usepackage[letterpaper,margin=1in]{geometry}
\usepackage{amsmath,amssymb,amsthm,booktabs,tikz}
\usepackage[hidelinks]{hyperref}
\hypersetup{pdftitle={Interlacing of genus polynomials for iterated 3-wheels and 3-prisms}}
\newtheorem{theorem}{Theorem}
\newtheorem{lemma}{Lemma}[section]
\newtheorem*{originalconj}{Conjecture 1.1}
\newtheorem{corollary}{Corollary}
\theoremstyle{remark}
\newtheorem*{remark}{Remark}
\theoremstyle{plain}
\begin{document}

\title[Iterated 3-wheels and 3-prisms]{Interlacing of genus polynomials for
iterated 3-wheels and 3-prisms}

\author{Shi-Mei Ma}
\address{School of Mathematics and Statistics, Shandong University of Technology, Zibo, Shandong 255000, P.R. China}
\email{shimeimapapers@163.com (S.-M. Ma)}



\date{}

\dedicatory{}

\begin{abstract} 
The genus polynomial of a graph counts its cellular embeddings
on orientable surfaces by genus. We prove the real-rootedness
conjecture of Gross, Mansour, Tucker, and Wang for iterated
$3$-wheels directly from their third-order recurrence. We also
prove real-rootedness for iterated $3$-prisms, settling the
corresponding case of Stahl's Conjecture~6.9. More precisely,
the normalized genus polynomials $W_n$ and $P_n$ of these two
families have simple negative zeros and satisfy the strict
interlacing chain $W_n\prec P_n\prec W_{n+1}$.
Hence both genus distributions are log-concave.
The three entries of Stahl's prism generating vector $M_8^n v_8$
also have pairwise strictly interlacing zeros for $n\ge1$.
We obtain further interlacing relations by separating extensions
of wheel embeddings according to whether they preserve the
genus or increase it by one.
\end{abstract}

\maketitle

\section{Introduction}\label{sec:recintro}

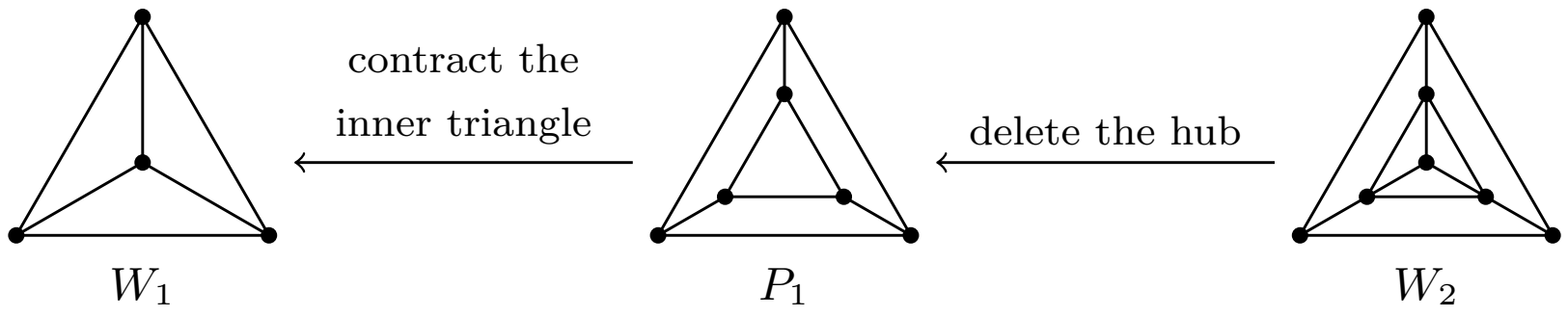
\begin{figure}[!htbp]
\centering
\begin{tikzpicture}[x=1cm,y=1cm,line width=.55pt,
 every node/.style={font=\small},tri/.style={line join=round}]
\foreach \shift/\layers/\hub in {0/1/1,4.4/2/0,8.8/2/1}{
 \begin{scope}[xshift=\shift cm]
 \foreach \angle in {90,210,330}{
  \coordinate (o\angle) at (\angle:1);
  \coordinate (i\angle) at (\angle:.47);
 }
 \draw[tri] (o90)--(o210)--(o330)--cycle;
 \ifnum\layers=2
  \draw[tri] (i90)--(i210)--(i330)--cycle;
  \foreach \angle in {90,210,330}{
   \draw (i\angle)--(o\angle);
   \fill (i\angle) circle (1.6pt);
  }
 \fi
 \ifnum\hub=1
  \foreach \angle in {90,210,330}{
   \ifnum\layers=2 \draw (0,0)--(i\angle);
   \else \draw (0,0)--(o\angle);\fi
  }
  \fill (0,0) circle (1.6pt);
 \fi
 \foreach \angle in {90,210,330}{\fill (o\angle) circle (1.6pt);}
 \end{scope}
}
\draw[<-] (1.04,0)--(3.36,0) node[midway,above,align=center,font=\footnotesize]{contract the\\inner triangle};
\draw[<-] (5.44,0)--(7.76,0) node[midway,above,font=\footnotesize]{delete the hub};
\node at (0,-.85) {$W_1$}; \node at (4.4,-.85) {$P_1$}; \node at (8.8,-.85) {$W_2$};
\end{tikzpicture}
\caption{The first wheel $K_4$, the triangular prism and the second wheel.}\label{fig:graphs}
\end{figure}

The iterated $3$-prism on $n+1$ triangles is the Cartesian
product of a $3$-cycle and a path on $n+1$ vertices. Contract
one end triangle to a vertex, called the \emph{hub}, and delete
the resulting loops. This gives the $n$th iterated $3$-wheel.
The same prism can also be obtained by deleting the hub of the
$(n+1)$st wheel (Figure~\ref{fig:graphs}). We shall show how
the zeros of the genus polynomials of these three graphs interlace.

We consider cellular embeddings of a finite connected graph $G$
in a closed oriented surface of genus $g$. Thus the surface is
a sphere with $g$ handles and each face is an open disk. We
count embeddings by \emph{rotation systems}, specifying a cyclic
order of the edge ends at each vertex. Distinct systems
are counted separately even if related by an automorphism of $G$.
To trace a face, enter a vertex along an edge and leave along
its successor in the cyclic order. Each directed edge occurs
in exactly one such walk. Filling the resulting boundaries
with disks determines the embedding~\cite{GT}. If there are
$V$ vertices, $E$ edges and $F$ faces, Euler's formula gives
$V-E+F=2-2g$.

The number $\gamma(G,g)$ of embeddings of genus $g$ is the
coefficient of $x^g$ in the \emph{genus polynomial}
$\sum_{g\ge0}\gamma(G,g)x^g$. The sequence of these coefficients
is the \emph{genus distribution} of $G$~\cite[Section~3.7]{LW}.
For example, the first wheel is $K_4$. In Figure~\ref{fig:graphs}
its four faces are triangles, including the outer face.
Thus $4-6+4=2$ and $g=0$. Reversing the cyclic order at the
hub merges the three incident faces and leaves the outer face
unchanged. Now $4-6+2=0$ and $g=1$. Altogether $K_4$ has two
embeddings of genus zero and fourteen of genus one, giving the
genus polynomial $2+14x$, see~\cite[Example~2.1]{PKG}.

For $n\ge1$, let $W_n$ and $P_n$ be half the genus polynomials
of the $n$th wheel and the prism on $n+1$ triangles, respectively.
We follow the normalization of~\cite{GMTW} for wheels and use
the same factor for prisms. Thus $W_1=1+7x$. The triangular
prism has $2$, $38$ and $24$ embeddings of genera $0$, $1$ and
$2$, respectively, so $P_1=1+19x+12x^2$. For the recurrences
we take $W_0=1/27$ and $P_0=4/27$ as formal initial values.

Gross, Robbins, and Tucker~\cite{GRT} conjectured that the genus
distribution of every graph is log-concave, that is,
$\gamma(G,g)^2\ge\gamma(G,g-1)\gamma(G,g+1)$ for $g\ge1$.
By Newton's inequalities this would follow from Stahl's
conjecture that every genus polynomial has only real
zeros~\cite[Conjecture~6.4]{Stahl}.

Both conjectures fail in general. The graph proposed as a
counterexample to Stahl's conjecture by Liu and
Wang~\cite[Remark~3.12]{LW} in fact has a genus polynomial
with four negative zeros, as Chen~\cite{Chen08} showed by
correcting the generating matrix. Chen and Liu~\cite{CL}
subsequently found counterexamples, and Carr, Dhaliwal, and
Mohar~\cite{CDM} found counterexamples among cubic graphs.
Mohar~\cite[Theorem~9]{Mohar} showed that even for a
$4$-connected graph, log-concavity can fail at arbitrarily
many consecutive indices.

In an ordinary wheel the hub is adjacent to every vertex of
the rim. For these graphs Chen, Gross, and Mansour~\cite{CGM}
obtained formulas for the genus distributions, and Chen and
Yang~\cite[Theorem~1.6]{CY} proved real-rootedness. In the
iterated $3$-wheels the hub always has degree three. For this
family Gross, Mansour, Tucker, and Wang made the following
conjecture.

\Needspace{10\baselineskip}
\begin{originalconj}[{\cite{GMTW}}]
Let $W_0=1/27$, $W_1=1+7x$ and $W_2=1+139x+1120x^2+468x^3$.
Let
\begin{equation}\label{eq:orig}
 W_n=(1+144x)W_{n-1}+54x(2-29x+306x^2)W_{n-2}-5832x^3(1-11x)W_{n-3}
\end{equation}
for $n\ge3$.
Then each $W_n$ is real-rooted.
\end{originalconj}

Gross, Mansour, Tucker, and Wang proved real-rootedness for
iterated claws~\cite{Claws} and verified Conjecture~1.1
computationally for $n\le220$~\cite[p.~1262]{GMTW}.
Their general results in~\cite{GMTW,GMTWII} concern second-order
recurrences with one linear and one constant coefficient.
Our first result follows directly from~\eqref{eq:orig}.

\begin{theorem}\label{th:wheel}
For \(n\ge1\), all zeros of \(W_n\) are simple and negative.
\end{theorem}

For triangular prisms, Stahl gave a genus generating matrix
in Example~6.8 and conjectured real-rootedness in
Conjecture~6.9~\cite{Stahl}. His graphs have three additional
pendant edges, which only multiply the genus polynomial by
a constant, as we shall see in Section~\ref{sec:cross}.
Liu and Wang~\cite[Conjecture~3.7]{LW} considered the eight
families in their Example~3.6. Their criterion for $2\times2$
matrices (Proposition~3.10) settles the first six cases
(Proposition~3.11). The prism matrix in Example~3.6(viii)
has order three.

Poshni, Khan, and Gross~\cite{PKG} derived recurrences
for the partitioned genus distributions of the wheels and
used them to compute the genus distributions of the prisms.
In our notation their Remark~3.5 and Theorem~3.6 give
\[
 [x^g]W_n\le [x^g]P_n\le [x^g]W_{n+1}
 \qquad(n\ge1,\ g\ge0).
\]
They also asked whether these recurrences could be used to
prove log-concavity of the full genus distributions of both
families~\cite[Question~1]{PKG}.

Fix a vertex of degree at most four. Gross, Mansour, Tucker,
and Wang~\cite[Theorem~4.3]{GMTWLC} proved that the genus
distribution is log-concave when the rotations at all other
vertices are fixed. Summing the local genus polynomials over
all choices of these rotations gives the full genus
polynomial~\cite[Theorem~2.2]{GMTWLC}. Since addition need
not preserve log-concavity, the local theorem alone does
not answer Question~1.

Our second result gives strict interlacing in the same order
as the coefficientwise inequalities of Poshni, Khan, and Gross.
Following Liu and Wang~\cite{LW},
we write $f\prec g$ for two nonconstant polynomials with
positive leading coefficients if their zeros are all real
and simple, alternate strictly, and the rightmost zero belongs
to $g$. Thus $\deg g=\deg f$ or $\deg g=\deg f+1$. In the
first case the leftmost zero belongs to $f$, and in the second
it belongs to $g$. We call both orders \emph{strict interlacing}.

\begin{theorem}\label{th:cross}
For \(n\ge1\), all zeros of \(P_n\) are simple and negative, and
\(W_n\prec P_n\prec W_{n+1}\).
\end{theorem}

This proves the triangular-prism case of Stahl's Conjecture~6.9.
It also shows that the sequence $W_1,P_1,W_2,P_2,\ldots$ is a
generalized Sturm sequence in the sense of Liu and Wang~\cite[p.~544]{LW}.
The degree increases by one at each step except that $W_{2n}$
and $P_{2n}$ have the same degree for every $n\ge1$.
Newton's inequalities now give log-concavity of both genus
distributions, answering Question~1 of Poshni, Khan, and
Gross~\cite[p.~439]{PKG}.

To see the first two interlacings, recall that $-1/7$ is the
only zero of $W_1$. Direct substitution gives the following
signs.
\begin{center}
\begin{tabular}{c ccccc}
\toprule
$x$ & $-2$ & $-1/7$ & $-1/10$ & $-1/50$ & $0$\\
\midrule
$P_1(x)$ & $+$ & $-$ & $-$ & $+$ & $+$\\
$W_2(x)$ & $+$ & $+$ & $-$ & $-$ & $+$\\
\bottomrule
\end{tabular}
\end{center}

Since $P_1$ has degree two, it has a simple zero in each of
the intervals $(-2,-1/7)$ and $(-1/10,-1/50)$.

\Needspace{4\baselineskip}
Since $W_2$ is cubic with positive leading coefficient, it has
a simple zero in each of the intervals
\[
 (-\infty,-2),\qquad (-1/7,-1/10),\qquad (-1/50,0).
\]
Thus $W_1\prec P_1\prec W_2$. The table shows that the
two zeros of $(1+10x)W_1$ separate the three zeros of $W_2$.

In Section~\ref{sec:rec} we prove Theorem~\ref{th:wheel} by
showing that the factor $1+10x$ works at every step. In
Section~\ref{sec:cross} we derive a recurrence for the prisms
and prove Theorem~\ref{th:cross}. We also show that the three
entries of Stahl's generating vector interlace pairwise.

Each extension of a wheel embedding to a prism embedding
either preserves the genus or increases it by one. Counting
the two classes by the genus of the original embedding gives
two polynomials whose zeros strictly interlace
(Corollary~\ref{cor:extensions}).

\linespread{1.11}\selectfont
\clubpenalty=8500
\widowpenalty=8500
\setlength{\abovedisplayskip}{9pt plus 2pt minus 2pt}
\setlength{\belowdisplayskip}{9pt plus 2pt minus 2pt}
\setlength{\belowdisplayshortskip}{6pt plus 2pt minus 1pt}
\section{Proof of Theorem~\ref{th:wheel}}\label{sec:rec}

We prove $(1+10x)W_n\prec W_{n+1}$ for $n\ge1$ using only
the initial values and recurrence in Conjecture~1.1.
In Section~\ref{sec:cross} we verify that the embedding counts
give the same polynomials.

By~\eqref{eq:orig}, $W_n(0)=1$
for $n\ge1$. The three multipliers in~\eqref{eq:orig} have
positive leading coefficients. Hence so does each $W_n$, and
terms of highest degree cannot cancel.

Starting with $0,1,3$, the degrees increase alternately by one
and two. Indeed, suppose this holds up to $n-1$, where $n\ge3$.
The last increase is at most two and the preceding one is at
least one. Thus
\[
 1+\deg W_{n-1}\le 3+\deg W_{n-2},\qquad
 4+\deg W_{n-3}\le 3+\deg W_{n-2}.
\]
The middle term therefore has maximal degree. Since the leading
coefficients are positive, $\deg W_n=3+\deg W_{n-2}$, so the last
two increases sum to three. This proves the assertion and gives
$\deg W_n=\lfloor 3n/2\rfloor$.

For any real $a$, $(x-a)W_n$ therefore has the same degree as
$W_{n+1}$ or one less. In both cases we can test interlacing
by the following elementary sign criterion (see also
Fisk~\cite[Lemma~1.20]{Fisk}).

Let $f$ and $g$ be real polynomials with positive leading
coefficients and $1\le\deg f\le\deg g\le\deg f+1$.
If $f$ has only simple real zeros, then
\[
 f\prec g\quad\Longleftrightarrow\quad
 f'(s)g(s)<0\quad\text{at every zero $s$ of $f$}.
\]
If $g$ has only simple real zeros, then
\[
 f\prec g\quad\Longleftrightarrow\quad
 f(s)g'(s)>0\quad\text{at every zero $s$ of $g$}.
\]
Equivalently, the two signs may be written as $g(s)/f'(s)<0$
and $f(s)/g'(s)>0$, respectively.

To see the necessity, write $f(x)=b\prod_t(x-t)$. At a simple
zero $s$ of $f$ we have $f'(s)=b\prod_{t\ne s}(s-t)$. Thus the
sign of $f'(s)$ is determined by the number of zeros of $f$
to the right of $s$. If $f\prec g$, then $g$ has one more zero
than $f$ to the right of $s$, so $g(s)$ and $f'(s)$ have opposite
signs. At a zero of $g$ the two counts are equal, giving the
second sign.

Conversely, suppose the first sign condition holds. By Rolle's
theorem $f'$ has a zero in each gap between successive zeros
of $f$. These zeros exhaust its degree and hence are simple.
Thus the signs of $f'$ at the zeros of $f$ alternate, ending
with a positive sign. Hence $g$ changes sign across each gap and is negative at the
largest zero of $f$. Since its leading coefficient is positive,
there is one zero of $g$ in each gap and one to the right. If $\deg g=\deg f+1$, there is also a zero on the left.
Indeed, at the smallest zero of $f$ the sign of $g$ is
$(-1)^{\deg f}$, opposite to its sign far to the left.

Under the second sign condition, the same argument gives a
zero of $f$ in each gap between successive zeros of $g$. If the
degrees are equal, there is one more on the left, since the sign
of $f$ at the smallest zero of $g$ is $(-1)^{\deg g-1}$.
In each case the number of distinct zeros equals the degree,
so all are simple.

To prove $(x-a)F_n\prec F_{n+1}$ by induction, we must check
a sign at each zero of $F_n$ and another at $a$. At the zeros
of $F_n$ the preceding interlacing lets us compare $F_{n+1}$
directly with $F_{n-1}$. At $a$ we need only compare consecutive
values.

\Needspace{12\baselineskip}
\begin{lemma}\label{lem:insert-zero}
Let $F_m,F_{m+1},\ldots$ be real polynomials with positive
leading coefficients and positive constant terms. Suppose
that successive degrees increase by one or two and that
\[
 F_{n-1}(s)F_{n+1}(s)<0
 \quad\text{whenever $n>m$, $s<0$ and $F_n(s)=0$.}
\]
Let $a<0$ satisfy $(x-a)F_m\prec F_{m+1}$, with all zeros
of $F_{m+1}$ negative. Then
\[
 (x-a)F_n\prec F_{n+1}\quad(n\ge m)
\]
if and only if $F_m(a),F_{m+1}(a),\ldots$ alternate strictly
in sign. In this case all the polynomials have only simple
negative zeros.
\end{lemma}

\begin{proof}
Put $G=(x-a)F_n$. If $G\prec F_{n+1}$, then
$F_n(a)F_{n+1}(a)=G'(a)F_{n+1}(a)<0$. This proves necessity.

Conversely, suppose that the signs alternate. The assertion
holds for the initial pair by hypothesis. In particular, all
zeros of $F_m$ are simple and negative since they lie to the
left of the largest zero of $F_{m+1}$.

Suppose now that $n>m$, $(x-a)F_{n-1}\prec F_n$, and all
zeros of $F_n$ are negative. Since $F_n(a)\ne0$, all zeros
of $G$ are simple. We shall show that $G'(s)F_{n+1}(s)<0$
at each of them.

At $a$ this follows from $G'(a)=F_n(a)$ and the alternation
of signs. At a zero $s$ of $F_n$, the preceding interlacing
and the hypothesis on the two neighboring polynomials give
\[
 G'(s)F_{n-1}(s)=(s-a)F_n'(s)F_{n-1}(s)>0,\qquad
 F_{n-1}(s)F_{n+1}(s)<0.
\]
Thus $G'(s)$ has the sign of $F_{n-1}(s)$, and again
$G'(s)F_{n+1}(s)<0$.

Now $\deg G\le\deg F_{n+1}\le\deg G+1$, so $G\prec F_{n+1}$.
At the largest zero of $G$, its derivative is positive and
$F_{n+1}$ is negative. Since $F_{n+1}(0)>0$, the unique zero
of $F_{n+1}$ to the right of this point lies below zero.
This completes the induction.
\end{proof}

For the recurrence~\eqref{eq:orig}, setting $x$ equal to a
zero of $W_n$ leaves two terms in $W_{n+1}$. The term in
$W_{n-1}$ has negative coefficient. It suffices to show that
it is strictly larger in absolute value than the term in
$W_{n-2}$. We allow arbitrary initial polynomials in the next
lemma so that we can use it again for the prisms.

\Needspace{7\baselineskip}
\begin{lemma}\label{lem:scalar-local}
Let $F_0,F_1,F_2$ be real polynomials and define $F_n$ for
$n\ge3$ by the recurrence~\eqref{eq:orig} with $F$ in place
of $W$. Suppose that $s<0$, $F_0(s)>0$, and
\begin{equation}\label{eq:initial-size}
 \max\left\{\frac{|F_1(s)|}{-6s},\frac{|F_2(s)|}{36s^2}\right\}
 >F_0(s).
\end{equation}
If $F_n(s)=0$ for some $n\ge2$, then
$F_{n-1}(s)F_{n+1}(s)<0$.
\end{lemma}

\begin{proof}
At a negative zero $s$ of $F_n$ the recurrence gives
\[
 F_{n+1}(s)=54s(2-29s+306s^2)F_{n-1}(s)
              -5832s^3(1-11s)F_{n-2}(s).
\]
Put $u_j=F_j(s)/(-6s)^j$. We shall show that $|u_{n-1}|$ is
the largest of $|u_0|,\ldots,|u_n|$. This will give the bound
on $|F_{n-2}(s)|$ needed to compare the two terms.

Write the last two coefficients
of the recurrence as $6sb$ and
$36s^2c$, where
\[
 b=9(2-29s+306s^2),\qquad c=-162s(1-11s).
\]
Here $b,c>0$. Substituting $F_j(s)=(-6s)^ju_j$ in the
recurrence for $F_{j+2}(s)$ and dividing by $(-6s)^{j+1}$ gives
\[
 -6s u_{j+2}=(1+144s)u_{j+1}-b u_j+c u_{j-1}.
\]
Solving for the term in $u_j$, we obtain
\begin{equation}\label{eq:scaled}
 b u_j=(1+144s)u_{j+1}+6s u_{j+2}+c u_{j-1}
 \qquad(j\ge1).
\end{equation}
Now $b$ exceeds the sum of the absolute values of the three
coefficients on the right. Indeed, $|1+144s|\le1-144s$, so
\[
\begin{aligned}
 b-\bigl(|1+144s|-6s+c\bigr)
 &\ge 9(2-29s+306s^2)-1+150s+162s(1-11s)\\
 &=17+51s+972s^2>0,
\end{aligned}
\]
since $51^2-4\cdot17\cdot972<0$. In particular, $0<c<b$.

Choose $j$ so that $|u_j|$ is largest among $|u_0|,\ldots,|u_n|$.
By~\eqref{eq:initial-size}, at least one of $|u_1|$ and $|u_2|$
exceeds $u_0>0$. Since $u_n=0$, we have $1\le j\le n-1$.
For $n=2$ this already gives $j=n-1$.
If $j\le n-2$, then $j-1$, $j+1$ and $j+2$ all lie between
$0$ and $n$. Hence by~\eqref{eq:scaled},
\[
\begin{aligned}
 b|u_j|
 &=\bigl|(1+144s)u_{j+1}+6s u_{j+2}+c u_{j-1}\bigr|\\
 &\le |1+144s|\,|u_{j+1}|-6s|u_{j+2}|+c|u_{j-1}|\\
 &\le \bigl(|1+144s|-6s+c\bigr)|u_j|\\
 &< b|u_j|,
\end{aligned}
\]
a contradiction.
Thus $j=n-1$, so $u_{n-1}\ne0$ and $|u_{n-2}|\le|u_{n-1}|$.
It follows that $F_{n-1}(s)\ne0$ and
\[
 |F_{n-2}(s)|\le\frac{|F_{n-1}(s)|}{-6s}.
\]
Since $0<c<b$, we obtain
$36s^2c\,|F_{n-2}(s)|\le(-6s)c\,|F_{n-1}(s)|
 <(-6s)b\,|F_{n-1}(s)|$.
Hence $F_{n+1}(s)=6sbF_{n-1}(s)+36s^2cF_{n-2}(s)$ has the
sign of $6sbF_{n-1}(s)$. As $6sb<0$, we have
$F_{n-1}(s)F_{n+1}(s)<0$,
as desired. This completes the proof.
\end{proof}

\Needspace{7\baselineskip}
\begin{lemma}\label{lem:wheel-factor}
For $n\ge1$, we have $(1+10x)W_n\prec W_{n+1}$, with all
zeros negative.
\end{lemma}

\begin{proof}
We apply Lemma~\ref{lem:insert-zero} with $m=1$ and $a=-1/10$.
Lemma~\ref{lem:scalar-local} will give the sign at the negative
zeros of $W_n$. At $-1/10$ we compare the sizes of consecutive values
to prove that their signs alternate.

For the initial pair, recall that $W_1(-1/7)=0$ and
\[
 W_2(-1/7)=\frac{904}{343}>0,\qquad
 W_2(-1/10)=-\frac{271}{125}<0,\qquad W_2(0)=1.
\]
Since $W_2$ is cubic with positive leading coefficient, these
signs give $(1+10x)W_1\prec W_2$, as in the introduction.

To apply Lemma~\ref{lem:scalar-local}, we verify~\eqref{eq:initial-size}
for every $s<0$. Only the case $|W_1(s)|\le(-6s)W_0$ needs
attention. We must then show that $|W_2(s)|>36s^2W_0$.
Since $139-7=132$, subtracting $(1+132s)W_1(s)$ from $W_2(s)$
cancels the constant and linear terms. Thus
\[
 W_2(s)=(1+132s)W_1(s)+s^2(196+468s).
\]
Now $|1+7s|\le(-6s)W_0=-2s/9<-s$, so $s<1+7s<-s$, or
$-1/6<s<-1/8$. On this interval $|1+132s|=-1-132s<-132s$
and $196+468s>196-468/6=118$. Hence
\[
\begin{aligned}
 W_2(s)&\ge s^2(196+468s)-|1+132s|\,|W_1(s)|\\
       &>118s^2-(-132s)(-2s/9)
        =\left(118-\frac{88}{3}\right)s^2\\
       &>\frac43s^2=36s^2W_0.
\end{aligned}
\]
Thus Lemma~\ref{lem:scalar-local} gives
\begin{equation}\label{eq:wheel-sign}
 W_{n-1}(s)W_{n+1}(s)<0
 \qquad\text{if }n\ge2,\quad s<0,\quad W_n(s)=0.
\end{equation}

It remains to prove alternation at $-1/10$. In the rest of
this proof we suppress this argument. The recurrence becomes
\[
 W_{n+1}=-\frac{67}{5}W_n-\frac{5373}{125}W_{n-1}
                         +\frac{15309}{1250}W_{n-2}
 \qquad(n\ge2).
\]
If $n\ge3$ and the signs alternate from $W_1$ through $W_n$,
the last two terms have the sign of $W_n$ and oppose the first
term. To control their sizes we prove the stronger inequality
\[
 -\frac{W_{n+1}}{W_n}>7\qquad(n\ge1).
\]
We have $W_1=3/10$, $W_2=-271/125$, and
\[
 W_3=\frac{67}{5}\cdot\frac{271}{125}
     -\frac{5373}{125}\cdot\frac3{10}
     +\frac{15309}{1250}\cdot\frac1{27}=\frac{10381}{625}.
\]
Consequently,
\[
 -\frac{W_2}{W_1}=\frac{271/125}{3/10}=\frac{542}{75}>7,\qquad
 -\frac{W_3}{W_2}=\frac{10381/625}{271/125}=\frac{10381}{1355}>7.
\]
Suppose $n\ge3$ and all ratios up to $-W_n/W_{n-1}$ exceed seven.
Taking reciprocals for the last two ratios gives
\[
 0<-\frac{W_{n-1}}{W_n}<\frac17,\qquad
 0<\frac{W_{n-2}}{W_n}
 =\left(-\frac{W_{n-2}}{W_{n-1}}\right)
  \left(-\frac{W_{n-1}}{W_n}\right)<\frac1{49}.
\]
Dividing the recurrence by $-W_n$ and using these two bounds,
we obtain
\[
\begin{aligned}
 -\frac{W_{n+1}}{W_n}
 &=\frac{67}{5}+\frac{5373}{125}\frac{W_{n-1}}{W_n}
                -\frac{15309}{1250}\frac{W_{n-2}}{W_n}\\
 &>\frac{67}{5}-\frac{5373}{125\cdot7}
               -\frac{15309}{1250\cdot49}
  =7+\frac{83}{8750}>7.
\end{aligned}
\]

Thus the values at $-1/10$ alternate strictly in sign.
Lemma~\ref{lem:insert-zero} gives $(x+1/10)W_n\prec W_{n+1}$.
Multiplying the first polynomial by $10$ gives the assertion.
\end{proof}

Theorem~\ref{th:wheel} follows from Lemma~\ref{lem:wheel-factor}.

\setlength{\abovedisplayskip}{7pt plus 2pt minus 2pt}
\setlength{\belowdisplayskip}{7pt plus 2pt minus 2pt}
\linespread{1.08}\selectfont
\section{Proof of Theorem~\ref{th:cross}}\label{sec:cross}

We first express the three entries of Stahl's generating vector
in terms of $W_n$ and $P_n$. The resulting two recurrences
will give each interlacing separately.

Stahl~\cite[Example~6.8]{Stahl} gives the following matrix
and initial vector for triangular prisms, denoted by $M_8$
and $v_8$ in Liu and Wang~\cite[Example~3.6(viii)]{LW}.
\[
 M_8=\begin{pmatrix}
 0&162x&54\\
 24x^2&72x&12+108x\\
 11x^2&15x+117x^2&1+72x
 \end{pmatrix},
 \qquad
 v_8=\begin{pmatrix}
 8\\
 4+4x\\
 1+7x
 \end{pmatrix}.
\]

In Stahl's Figure~14 each vertex of one end triangle has an
additional pendant edge. For $n\ge1$ each of these vertices
has degree three before the edge is added. There are three
places to insert the edge in the cyclic order, and the rotation
at the leaf is unique. The face containing the new edge follows
it to the leaf and back. Thus $F$ is unchanged, while $V$ and
$E$ each increase by one. The genus stays the same.

Deleting the three pendant edges recovers the original rotation
system. Hence the first entry of $M_8^n v_8$, the genus
polynomial of Stahl's graph on $n+1$ triangles, is
$3^3\cdot 2P_n=54P_n$. For a single triangle there are two
choices at each vertex, giving $2^3=8=54P_0$. It therefore
suffices to prove real-rootedness of $P_n$ to settle this case
of Stahl's conjecture.

For the first two vectors we have
\[
 v_8=\begin{pmatrix}54P_0\\4+4x\\W_1\end{pmatrix},\qquad
 M_8v_8=\begin{pmatrix}54P_1\\12+480x+1236x^2\\W_2\end{pmatrix}.
\]
This suggests that the last entry of $M_8^{n-1}v_8$ is $W_n$.
If so, the first row
of $M_8$ determines the middle entry. Indeed, $162x$ times
the middle entry plus $54W_n$ equals $54P_n$, the first
entry of $M_8^nv_8$. Thus the middle entry
must be $(P_n-W_n)/(3x)$.

\Needspace{14\baselineskip}
\begin{lemma}\label{lem:common}
For $n\ge1$, we have
\begin{equation}\label{eq:coordinates}
 M_8^{n-1}v_8=
 \begin{pmatrix}
 54P_{n-1}\\[2pt]
 (P_n-W_n)/(3x)\\[2pt]
 W_n
 \end{pmatrix}.
\end{equation}
For $n\ge1$ the two polynomials satisfy the recurrences
\begin{align}
 W_{n+1}&=(33x-4)W_n+(39x+5)P_n+594x^2P_{n-1},
 \label{eq:wheel-pair}\\
 P_{n+1}&=(324x^2-3x-4)W_n+(111x+5)P_n+54x^2(72x+11)P_{n-1}.
 \label{eq:prism-elim}
\end{align}
\end{lemma}

\begin{proof}
We first show that the recurrences~\eqref{eq:wheel-pair}
and~\eqref{eq:prism-elim} imply~\eqref{eq:coordinates}.
The calculation explains the coefficients in both recurrences.
We then prove the recurrences by counting embeddings.

For $n=1$ the proposed column is $v_8$, since $54P_0=8$,
$P_1-W_1=3x(4+4x)$ and $W_1=1+7x$. For the induction step
multiply the column in~\eqref{eq:coordinates} by $M_8$.
We may take $x\ne0$ for now. The first entry becomes
$54(P_n-W_n)+54W_n=54P_n$. The last entry is
\[
\begin{aligned}
 &11x^2\cdot54P_{n-1}+(15x+117x^2)\frac{P_n-W_n}{3x}+(1+72x)W_n\\
 &\quad=594x^2P_{n-1}+(5+39x)(P_n-W_n)+(1+72x)W_n\\
 &\quad=(33x-4)W_n+(39x+5)P_n+594x^2P_{n-1}.
\end{aligned}
\]
Thus~\eqref{eq:wheel-pair} gives the desired last entry
$W_{n+1}$. For the middle entry it suffices to check that
$3x$ times this entry plus the last entry gives $P_{n+1}$.
By the second row of $M_8$, $3x$ times the middle entry is
\[
\begin{aligned}
 &3x\left(24x^2\cdot54P_{n-1}
          +72x\frac{P_n-W_n}{3x}+(12+108x)W_n\right)\\
 &\quad=3888x^3P_{n-1}+72xP_n+(324x^2-36x)W_n.
\end{aligned}
\]
Adding the last entry gives the right side of~\eqref{eq:prism-elim},
since
\[
\begin{aligned}
 (33x-4)+(324x^2-36x)&=324x^2-3x-4,\\
 (39x+5)+72x&=111x+5,\\
 594x^2+3888x^3&=54x^2(72x+11).
\end{aligned}
\]
Thus~\eqref{eq:prism-elim} gives the desired middle entry
$(P_{n+1}-W_{n+1})/(3x)$.

It remains to prove the two recurrences. Following Poshni,
Khan, and Gross~\cite[Section~2.2]{PKG}, we classify wheel
embeddings by the face-boundary walks through the hub.
For the $n$th wheel and genus $i$, let $a_i$
count the embeddings in which three distinct walks visit the
hub, and $b_i$ those in which one walk visits it twice and
another once. In the remaining embeddings a single walk visits
the hub three times. Label the incident edges $1,2,3$ in their
cyclic order at the hub. The successive departures of this
walk have cyclic order $(132)$ or $(123)$. Denote the two counts
by $c'_i$ and $c''_i$, respectively~\cite[Figure~2.2]{PKG}.

Only three of these counts are needed. By Corollary~2.5
of~\cite{PKG}, $c'_{i+1}=a_i$ for $i\ge0$. Also $c'_0=0$ for
the first wheel and remains zero by (2.7) of~\cite{PKG}.
Thus $\sum_i c'_i x^i=x\sum_i a_i x^i$. Put
\[
 z_n=\frac12\sum_{i\ge0}(a_i,b_i,c''_i)^{\mathsf T}x^i.
\]
Example~2.1 and Corollary~2.4 of~\cite{PKG} give
\[
 z_1=(1,6x,0)^{\mathsf T},\qquad z_{n+1}=Mz_n,\qquad
 M=\begin{pmatrix}
 1+72x&6+54x&27\\
 30x+234x^2&72x&162x\\
 22x^2&24x^2&0
 \end{pmatrix}.
\]
The coefficient of $x^i$ in $2W_n$ is $a_i+b_i+c'_i+c''_i$.
To obtain the prism, subdivide two fixed edges incident with
the hub and join the new vertices by an edge. Each new vertex
admits two cyclic orders. Conversely, deleting the added edge
and suppressing its endpoints recovers the unique wheel
embedding. Thus every prism embedding occurs exactly once.

We need only the genera of the extensions~\cite[Corollaries~3.3
and~3.4]{PKG}. At each new vertex choose a side for the new
edge. Joining two sides in the same face splits it and preserves
the genus. Joining different faces merges them and raises the
genus by one. Both assertions follow from Euler's formula.

In type $a$ the two edges share just one face, giving one
choice that preserves the genus. In type $b$ the three corners
at the hub belong to two faces. Thus one edge borders the same
face twice and the other two border both faces. If both selected
edges border both faces, either face gives one choice. Otherwise
the repeated face gives two choices. In types $c'$ and $c''$
all four choices preserve the genus. Hence, as in~\cite[(3.10)]{PKG},
\[
 2P_n=\sum_{i\ge0}\bigl((1+3x)a_i+(2+2x)b_i+4c'_i+4c''_i\bigr)x^i.
\]
Replacing $\sum_i c'_ix^i$ by $x\sum_i a_ix^i$ changes the
weight of $a_i$ to $1+x$ for wheels and to $1+3x+4x=1+7x$
for prisms. Thus
\begin{equation}\label{eq:rows}
 W_n=(1+x,1,1)z_n,\qquad P_n=(1+7x,2+2x,4)z_n.
\end{equation}
Since $M(0)z_1(0)=z_1(0)$, we have $z_n(0)=(1,0,0)^{\mathsf T}$
for every $n\ge1$. Thus $W_n(0)=P_n(0)=1$, and the middle
entry in~\eqref{eq:coordinates} is a polynomial.

It is convenient to take $z_0=(0,0,1/27)^{\mathsf T}$.
Then $Mz_0=z_1$, and the two rows in~\eqref{eq:rows} give
precisely the formal initial values $W_0=1/27$ and $P_0=4/27$.

\Needspace{5\baselineskip}
Let $w$ and $p$ be the rows in~\eqref{eq:rows}. To verify
\eqref{eq:wheel-pair}, use $z_{n+1}=Mz_n$ to write
\[
\begin{aligned}
 &W_{n+1}-(33x-4)W_n-(39x+5)P_n\\
 &\quad=\bigl[wM-(33x-4)w-(39x+5)p\bigr]z_n\\
 &\quad=11(2x^2,x,1)z_n.
\end{aligned}
\]
Similarly, for the prisms we obtain
\[
\begin{aligned}
 &P_{n+1}-(324x^2-3x-4)W_n-(111x+5)P_n\\
 &\quad=\bigl[pM-(324x^2-3x-4)w-(111x+5)p\bigr]z_n\\
 &\quad=(72x+11)(2x^2,x,1)z_n.
\end{aligned}
\]
Both differences involve the row $(2x^2,x,1)$. Multiplying
this row by $M$ gives $54x^2(1+7x,2+2x,4)=54x^2p$. Hence
\[
 (2x^2,x,1)z_n=(2x^2,x,1)Mz_{n-1}
              =54x^2p z_{n-1}=54x^2P_{n-1}.
\]
The two differences are therefore $594x^2P_{n-1}$ and
$54x^2(72x+11)P_{n-1}$, respectively. This proves
\eqref{eq:wheel-pair} and~\eqref{eq:prism-elim}. The induction
above gives~\eqref{eq:coordinates} for $x\ne0$. Since both
sides are polynomials, the identity holds also at $x=0$.
\end{proof}

Eliminating $W_n$ gives the same third-order recurrence for
the prisms as for the wheels.

\Needspace{7\baselineskip}
\begin{lemma}\label{lem:prism-rec}
For $n\ge3$, the prism polynomials satisfy
\begin{equation}\label{eq:prism-rec}
 P_n=(1+144x)P_{n-1}+54x(2-29x+306x^2)P_{n-2}-5832x^3(1-11x)P_{n-3},
\end{equation}
with initial values
\[
 P_0=\frac4{27},\qquad P_1=1+19x+12x^2,\qquad
 P_2=1+175x+2560x^2+4176x^3.
\]
\end{lemma}

\begin{proof}
The only wheel term in~\eqref{eq:prism-elim} is
$(324x^2-3x-4)W_n$. We express this product in terms of three
consecutive prism polynomials. Keeping the quadratic factor
will also allow us to use its negative zero in the proof of
Theorem~\ref{th:cross}.

Multiply~\eqref{eq:wheel-pair} by $324x^2-3x-4$ and subtract
$(33x-4)$ times~\eqref{eq:prism-elim}. The terms in $W_n$
cancel. For $n\ge1$ this gives
\begin{equation}\label{eq:cross-elim}
\begin{split}
 (324x^2-3x-4)W_{n+1}
 ={}&(33x-4)P_{n+1}+108x(117x^2-20x+1)P_n\\
    &+5832x^3(11x-1)P_{n-1}.
\end{split}
\end{equation}

The coefficients of $P_n$ and $P_{n-1}$ follow from
\[
\begin{aligned}
 &(39x+5)(324x^2-3x-4)-(33x-4)(111x+5)\\
 &\quad=12636x^3-2160x^2+108x=108x(117x^2-20x+1),\\[2pt]
 &594x^2(324x^2-3x-4)-54x^2(33x-4)(72x+11)\\
 &\quad=54x^2\bigl[11(324x^2-3x-4)-(33x-4)(72x+11)\bigr]\\
 &\quad=54x^2\cdot108x(11x-1)=5832x^3(11x-1).
\end{aligned}
\]

Replacing $n$ by $n-1$ in~\eqref{eq:cross-elim} gives
the product $(324x^2-3x-4)W_n$ needed
in~\eqref{eq:prism-elim}. Thus, for $n\ge2$,
\[
\begin{aligned}
 P_{n+1}={}&(324x^2-3x-4)W_n+(111x+5)P_n+54x^2(72x+11)P_{n-1}\\
 ={}&(33x-4)P_n+108x(117x^2-20x+1)P_{n-1}
                   +5832x^3(11x-1)P_{n-2}\\
    &+(111x+5)P_n+54x^2(72x+11)P_{n-1}\\
 ={}&(1+144x)P_n+54x(2-29x+306x^2)P_{n-1}
                  -5832x^3(1-11x)P_{n-2}.
\end{aligned}
\]
Here $(33x-4)+(111x+5)=1+144x$, and
\[
\begin{aligned}
 108x(117x^2-20x+1)+54x^2(72x+11)
 &=54x(234x^2-40x+2+72x^2+11x)\\
 &=54x(2-29x+306x^2).
\end{aligned}
\]
Replacing $n+1$ by $n$ gives~\eqref{eq:prism-rec} for $n\ge3$.

\Needspace{6\baselineskip}
Finally, $P_0$ and $P_1$ are known, and~\eqref{eq:prism-elim}
at $n=1$ gives
\[
\begin{aligned}
 P_2={}&(324x^2-3x-4)(1+7x)+(111x+5)(1+19x+12x^2)+8x^2(72x+11)\\
     ={}&1+175x+2560x^2+4176x^3.
\end{aligned}\qedhere
\]
\end{proof}

We can now identify the wheel polynomials of
Lemma~\ref{lem:common} with those of Conjecture~1.1.
By~\eqref{eq:prism-elim},
\[
 (324x^2-3x-4)W_n
 =P_{n+1}-(111x+5)P_n-54x^2(72x+11)P_{n-1}.
\]
For $n\ge4$ the smallest index on the right is $n-1\ge3$.
Thus~\eqref{eq:prism-rec} applies at all three indices.
The coefficients $1$, $-(111x+5)$ and $-54x^2(72x+11)$
are independent of $n$. Multiplying the three recurrences
by these coefficients and adding gives the same recurrence
for $(324x^2-3x-4)W_n$. Cancelling the common polynomial
factor gives~\eqref{eq:orig}.

When $n=3$, the term $P_{n-1}=P_2$ is an initial value,
so we check this case separately. Taking $n=1,2$ in~\eqref{eq:wheel-pair}
and using the initial values in Lemma~\ref{lem:prism-rec}, we obtain
\[
\begin{aligned}
 W_2&=(33x-4)W_1+(39x+5)P_1+88x^2\\
    &=1+139x+1120x^2+468x^3,\\
 W_3&=(33x-4)W_2+(39x+5)P_2+594x^2P_1\\
    &=1+391x+20326x^2+167094x^3+185436x^4.
\end{aligned}
\]

Since $5832W_0=216$, the right side of~\eqref{eq:orig}
for $n=3$ is
\[
\begin{aligned}
 &(1+144x)W_2+54x(2-29x+306x^2)W_1-216x^3(1-11x)\\
 &\quad=1+391x+20326x^2+167094x^3+185436x^4=W_3.
\end{aligned}
\]
Thus the recurrence and all three initial values agree.

We can also read off the degrees. The leading coefficients
of $P_0,P_1,P_2$ are positive and their degrees are $0,2,3$.
Suppose the increases alternate between two and one up to
$n-1$, where $n\ge3$. As for the wheels, this gives
\[
 1+\deg P_{n-1}\le3+\deg P_{n-2},\qquad
 4+\deg P_{n-3}\le3+\deg P_{n-2}.
\]
All three multipliers in~\eqref{eq:prism-rec} have positive
leading coefficients, so there is no cancellation. Hence
$\deg P_n=3+\deg P_{n-2}$, and the increases continue to
alternate. In summary,
\begin{equation}\label{eq:deg}
 \deg W_n=\left\lfloor\frac{3n}{2}\right\rfloor,\qquad
 \deg P_n=\left\lfloor\frac{3n+1}{2}\right\rfloor.
\end{equation}
Both polynomials have positive leading coefficients, and
$W_n(0)=P_n(0)=1$ for $n\ge1$.

\begin{proof}[Proof of Theorem~\ref{th:cross}]
We prove the two interlacings independently. For $P_n\prec W_{n+1}$
we evaluate~\eqref{eq:cross-elim} at the zeros of $P_n$.
For $W_n\prec P_n$ we derive a second identity and evaluate
it at the zeros of $W_n$.

\smallskip
\noindent\emph{The relation $P_n\prec W_{n+1}$.}
At a negative zero of $P_n$, only the terms in $P_{n+1}$
and $P_{n-1}$ remain on the right of~\eqref{eq:cross-elim}.
Their coefficients have opposite signs. To see that the
two terms have the same sign, we prove
\begin{equation}\label{eq:prism-sign}
 P_{n-1}(s)P_{n+1}(s)<0
 \qquad\text{if }n\ge1,\quad s<0,\quad P_n(s)=0.
\end{equation}

As for the wheels, we subtract a multiple of $P_1$ from $P_2$
to cancel the constant and linear terms. Since $175-19=156$,
$P_2(s)=(1+156s)P_1(s)-s^2(416-2304s)$.
At a negative zero of $P_1$, this gives $P_2(s)<0<P_0$,
proving~\eqref{eq:prism-sign} for $n=1$.

For $n\ge2$ we use Lemma~\ref{lem:scalar-local}. To check
\eqref{eq:initial-size}, let $s<0$ and suppose that
$|P_1(s)|\le(-6s)P_0=-8s/9<-s$. We must show that
$|P_2(s)|>36s^2P_0$.

Since $1+19s+12s^2<-s$, we have $1+20s<-12s^2<0$.
Thus $s<-1/20$ and $|1+156s|=-1-156s<-156s$. It follows that
\[
\begin{aligned}
 P_2(s)&\le |1+156s|\,|P_1(s)|-s^2(416-2304s)\\
       &<(-156s)(-s)-416s^2
        =-260s^2<-\frac{16}{3}s^2=-36s^2P_0.
\end{aligned}
\]
Thus~\eqref{eq:initial-size} holds, proving~\eqref{eq:prism-sign}.

To compare these signs with that of $P_n'$, we adjoin a
zero to $P_{n-1}$. The coefficient of $W_{n+1}$ in
\eqref{eq:cross-elim} suggests the choice. Let $c$ be the
negative zero of $324x^2-3x-4$. We claim that
\begin{equation}\label{eq:c}
 (x-c)P_{n-1}\prec P_n\qquad(n\ge1)
\end{equation}
with all zeros negative.
The same quadratic multiplies $W_n$ in~\eqref{eq:prism-elim}.
Setting $x=c$ in that recurrence gives
\[
 P_{n+1}(c)=(111c+5)P_n(c)+54c^2(72c+11)P_{n-1}(c).
\]
The quadratic defining $c$ takes the values $313/1250$ and
$-23/50$ at $-11/100$ and $-1/10$, respectively. Thus
$-11/100<c<-1/10$, so $111c+5<-61/10$ and $72c+11>77/25$.
The two coefficients in the recurrence are therefore negative
and positive, respectively.

Now $P_0>0$ and, since $19+12c>17$,
$P_1(c)=1+c(19+12c)<1+17c<0$. Whenever $P_n(c)$ and
$P_{n-1}(c)$ have opposite signs, both terms in the recurrence
have the sign of $P_{n-1}(c)$. Hence $(-1)^nP_n(c)>0$ for
all $n\ge0$.

Also, $P_1(c)<0<P_1(0)$. Since $P_1$ is quadratic with positive
leading coefficient, it has one zero to the left of $c$ and
one in $(c,0)$. Thus $(x-c)P_0\prec P_1$. In view of the
degrees in~\eqref{eq:deg} and the signs in~\eqref{eq:prism-sign},
Lemma~\ref{lem:insert-zero} with $m=0$ gives~\eqref{eq:c}
and the simplicity and negativity of all the zeros of $P_n$.

Now let $s$ be any zero of $P_n$. Then $s<0$, $s\ne c$ and
$(s-c)P_{n-1}(s)$ has the sign of $P_n'(s)$ by~\eqref{eq:c}.
Setting $x=s$ in~\eqref{eq:cross-elim} gives
\[
 (324s^2-3s-4)W_{n+1}(s)
 =(33s-4)P_{n+1}(s)+5832s^3(11s-1)P_{n-1}(s).
\]
By~\eqref{eq:prism-sign}, $P_{n+1}(s)$ and $P_{n-1}(s)$
have opposite signs. Since $33s-4<0$ and $5832s^3(11s-1)>0$,
both terms on the right have the sign of $P_{n-1}(s)$.

After multiplication by $s-c$, the right side has the sign
of $P_n'(s)$. The other zero of the quadratic is $-4/(324c)>0$,
so the coefficient of $W_{n+1}(s)$ on the left is
\[
 (s-c)(324s^2-3s-4)=(s-c)^2\left(324s+\frac4c\right)<0.
\]
Thus $W_{n+1}(s)/P_n'(s)<0$. Since $\deg W_{n+1}=\deg P_n+1$
by~\eqref{eq:deg}, the sign criterion gives $P_n\prec W_{n+1}$.

\smallskip
\noindent\emph{The relation $W_n\prec P_n$.}
We proved $W_1\prec P_1$ in the introduction, using
$P_1(-1/7)=-72/49<0$. Let $n\ge2$. By Theorem~\ref{th:wheel},
each zero of $W_n$ is negative. At each such zero, $W_{n-1}$
and $W_{n+1}$ have opposite signs by~\eqref{eq:wheel-sign}. We therefore seek an identity expressing
a multiple of $P_n$ in terms of $W_{n-1},W_n,W_{n+1}$.

At index $n-1$ the two recurrences~\eqref{eq:wheel-pair}
and~\eqref{eq:prism-elim} read
\[
\begin{aligned}
 W_n&=(33x-4)W_{n-1}+(39x+5)P_{n-1}+594x^2P_{n-2},\\
 P_n&=(324x^2-3x-4)W_{n-1}+(111x+5)P_{n-1}
                  +54x^2(72x+11)P_{n-2}.
\end{aligned}
\]
Since $594=11\cdot54$, subtracting $(72x+11)$ times the
first equation from $11$ times the second eliminates
$P_{n-2}$. We obtain
\begin{equation}\label{eq:staggered}
 11P_n=(72x+11)W_n+108x(11x-1)W_{n-1}-216x(13x-2)P_{n-1},
\end{equation}
where we have used
\[
\begin{aligned}
 11(324x^2-3x-4)-(72x+11)(33x-4)&=108x(11x-1),\\
 11(111x+5)-(72x+11)(39x+5)&=-216x(13x-2).
\end{aligned}
\]

To eliminate $P_{n-1}$ we return to~\eqref{eq:wheel-pair}
at index $n$, written as
\[
 594x^2P_{n-1}=W_{n+1}-(33x-4)W_n-(39x+5)P_n.
\]
Since $594/216=11/4$, multiplying~\eqref{eq:staggered}
by $11x$ makes its last term $-4(13x-2)\cdot594x^2P_{n-1}$.
Substitution gives
\[
\begin{aligned}
 121xP_n={}&11x(72x+11)W_n+1188x^2(11x-1)W_{n-1}\\
           &-4(13x-2)\bigl[W_{n+1}-(33x-4)W_n-(39x+5)P_n\bigr].
\end{aligned}
\]
Collecting the terms in $P_n$ gives
\begin{equation}\label{eq:wheel-elim}
\begin{split}
 (2028x^2-173x-40)P_n
 ={}&4(13x-2)W_{n+1}-(2508x^2-351x+32)W_n\\
    &-1188x^2(11x-1)W_{n-1}.
\end{split}
\end{equation}

Here the two quadratic coefficients come from
\[
\begin{aligned}
 4(13x-2)(39x+5)-121x&=2028x^2-173x-40,\\
 11x(72x+11)+4(13x-2)(33x-4)&=2508x^2-351x+32.
\end{aligned}
\]

Let $d$ be the negative zero of $2028x^2-173x-40$.
We shall show that $d$ can replace $-1/10$ in
Lemma~\ref{lem:wheel-factor}, that is,
\begin{equation}\label{eq:d}
 (x-d)W_n\prec W_{n+1}\qquad(n\ge1).
\end{equation}

For $n\ge2$, putting $x=d$ in~\eqref{eq:wheel-elim}
eliminates $P_n$ and gives
\[
 4(13d-2)W_{n+1}(d)
 =(2508d^2-351d+32)W_n(d)+1188d^2(11d-1)W_{n-1}(d).
\]
Since $d<0$, we have $4(13d-2)<0$, $2508d^2-351d+32>0$
and $11d-1<0$. After division by $4(13d-2)$ the coefficients
of $W_n(d)$ and $W_{n-1}(d)$ are therefore negative and
positive, respectively.

To check the initial signs, note that the quadratic defining
$d$ takes the values $4461/1250$ and $-121/50$ at $-11/100$
and $-1/10$. Thus $-11/100<d<-1/10$, and
$W_1(d)>1-77/100>0$. Since $139+1120d>15$, we have
\[
 W_2(d)=1+d(139+1120d)+468d^3<1+15d<0.
\]
If $W_{n-1}(d)$ and $W_n(d)$ have opposite signs, both terms
after division have the sign of $W_{n-1}(d)$. Induction gives
$(-1)^{n-1}W_n(d)>0$ for $n\ge1$.

Since $-1/7<d$ and $W_2(-1/7)>0>W_2(d)$, the cubic $W_2$
has one zero in each of $(-\infty,-1/7)$, $(-1/7,d)$ and $(d,0)$.
Hence $(x-d)W_1\prec W_2$. The degree condition and the signs
in~\eqref{eq:wheel-sign} are unchanged. Lemma~\ref{lem:insert-zero}
with $m=1$ now gives~\eqref{eq:d}.

Now let $s$ be a zero of $W_n$. By Theorem~\ref{th:wheel},
$s<0$. Since $n\ge2$, we may apply~\eqref{eq:d} at index
$n-1$ to get $(x-d)W_{n-1}\prec W_n$. Hence $s\ne d$ and
$(s-d)W_{n-1}(s)$ has the sign of $W_n'(s)$.
By~\eqref{eq:wheel-elim},
\[
 (2028s^2-173s-40)P_n(s)
 =4(13s-2)W_{n+1}(s)-1188s^2(11s-1)W_{n-1}(s).
\]
Here $4(13s-2)<0$ and $-1188s^2(11s-1)>0$. Thus both terms
on the right have the sign of $W_{n-1}(s)$ by~\eqref{eq:wheel-sign}.

On multiplying by $s-d$, the right side has the sign of
$W_n'(s)$. On the left, factoring the quadratic at $d$ gives
\[
 (s-d)(2028s^2-173s-40)=(s-d)^2\left(2028s+\frac{40}{d}\right)<0.
\]
Hence $P_n(s)/W_n'(s)<0$. Since $\deg P_n-\deg W_n$ is zero
or one by~\eqref{eq:deg}, it follows that $W_n\prec P_n$.
This completes the proof.
\end{proof}

\Needspace{6\baselineskip}
Lemma~\ref{lem:wheel-factor} and~\eqref{eq:d} give two choices
for the zero to adjoin to $W_n$. In fact, any point between
them will do.

\begin{corollary}\label{cor:zero-free}
Let $d$ be the negative zero of $2028x^2-173x-40$. For $n\ge1$,
$W_n$ has exactly $n-1$ zeros in $(-1/10,0)$ and no zero in
$[d,-1/10]$. Moreover,
\[
 (x-a)W_n\prec W_{n+1}\qquad(d\le a\le-1/10).
\]
\end{corollary}

\begin{proof}
Take $a=d$ or $a=-1/10$. By~\eqref{eq:d} and
Lemma~\ref{lem:wheel-factor}, $(x-a)W_n\prec W_{n+1}$ for
either choice. Suppose $W_n$ has $k$ zeros in $(a,0)$.
Together with $a$ they form $k+1$ consecutive zeros
of $(x-a)W_n$, ending with its largest zero. Interlacing puts
one zero of $W_{n+1}$ in each of the $k$ gaps and one to the
right of the largest zero. All other zeros lie to the left of
$a$. Since every zero is negative, the count in $(a,0)$
increases from $k$ to $k+1$. It starts at zero for $W_1$,
whose only zero is $-1/7<d$.

Thus $W_n$ has exactly $n-1$ zeros in each of $(d,0)$ and
$(-1/10,0)$. Subtracting the counts rules out zeros in
$(d,-1/10]$. The strict inequality
$(-1)^{n-1}W_n(d)>0$ in the proof of Theorem~\ref{th:cross}
excludes $d$ as well.

Neither $W_n$ nor $W_{n+1}$ has a zero in $[d,-1/10]$.
Thus $W_n(a)W_{n+1}(a)<0$ throughout this interval, as at $d$.
Moving the added zero from $d$ to $a$ leaves the order of
all the zeros in~\eqref{eq:d} unchanged.
\end{proof}

\begin{remark}
For prisms, $1+10x$ cannot replace $x-c$ in~\eqref{eq:c}.
In fact, $P_{14}$ and $P_{15}$ are both positive at $-1/10$.
To check this with integers, put $t_n=27\cdot50^nP_n(-1/10)$.
Substitution in~\eqref{eq:prism-rec} gives $t_0=4$, $t_1=-1053$,
$t_2=332370$, and
\[
 t_n=-670t_{n-1}-107460t_{n-2}+1530900t_{n-3}\qquad(n\ge3).
\]
Iteration gives $\lfloor P_{14}(-1/10)\rfloor=1408265642$ and
$\lfloor P_{15}(-1/10)\rfloor=16778236279$. In particular,
\[
 11<\frac{P_{15}(-1/10)}{P_{14}(-1/10)}<12.
\]
At $-1/10$ the derivative of $(1+10x)P_{14}$ is
$10P_{14}(-1/10)>0$. Strict interlacing would require
$P_{15}(-1/10)<0$. Hence $(1+10x)P_{14}\not\prec P_{15}$.
\end{remark}

\Needspace{11\baselineskip}
We return to the three entries of $M_8^{n-1}v_8$. For $n=2$
they are $54P_1$, $H$ and $W_2$, where
$H=(P_2-W_2)/(3x)=12+480x+1236x^2$. The leading coefficients
give the signs at $-\infty$. Substitution gives the remaining signs.
\begin{center}
\begin{tabular}{c cccccccc}
\toprule
$x$ & $-\infty$ & $-2$ & $-1$ & $-1/5$ & $-1/10$ & $-1/25$ & $-1/50$ & $0$\\
\midrule
$W_2(x)$ & $-$ & $+$ & $+$ & $+$ & $-$ & $-$ & $-$ & $+$\\
$P_1(x)$ & $+$ & $+$ & $-$ & $-$ & $-$ & $+$ & $+$ & $+$\\
$H(x)$   & $+$ & $+$ & $+$ & $-$ & $-$ & $-$ & $+$ & $+$\\
\bottomrule
\end{tabular}
\end{center}
For instance, $H$ has a zero in each of $(-1,-1/5)$ and
$(-1/25,-1/50)$. The signs account for all seven zeros.
From left to right they belong to $W_2$, $P_1$, $H$, $W_2$,
$P_1$, $H$ and $W_2$, respectively. Thus the three entries interlace in pairs.
For $n\ge2$, Theorem~\ref{th:cross} gives $P_{n-1}\prec W_n$.
It remains to locate the zeros of the middle entry.

\begin{corollary}
For $n\ge2$, the three entries of $M_8^{n-1}v_8$ have simple
negative zeros and satisfy
\[
 54P_{n-1}\prec\frac{P_n-W_n}{3x}\prec W_n,\qquad
 54P_{n-1}\prec W_n.
\]
\end{corollary}

\begin{proof}
Write $H=(P_n-W_n)/(3x)$ for the middle entry. When $n$
is even, $P_n$ and $W_n$ have the same degree, so their
leading terms might cancel. The signs of $H$ at the zeros
of $P_{n-1}$ will determine both its degree and the first
interlacing.

All entries of $M_8$ and $v_8$ have nonnegative coefficients,
so the same holds for their product in~\eqref{eq:coordinates} and
in particular for $H$. At $x=0$ the second row of $M_8$ is twelve times
the third. Applying this observation to the last multiplication
in $M_8(0)^{n-1}v_8(0)$ gives $H(0)=12W_n(0)=12$ for $n\ge2$.
Thus $H$ has positive leading coefficient and no nonnegative
zero.

To find these signs, subtract $11W_n$ from both sides of
\eqref{eq:staggered} and divide by $3x$. This gives
\[
\begin{aligned}
 11H&=\frac{72xW_n+108x(11x-1)W_{n-1}+216x(2-13x)P_{n-1}}{3x}\\
    &=24W_n+36(11x-1)W_{n-1}+72(2-13x)P_{n-1}.
\end{aligned}
\]
Let $s$ be a zero of $P_{n-1}$. Since
$W_{n-1}\prec P_{n-1}\prec W_n$, we have
\[
 \frac{W_{n-1}(s)}{P_{n-1}'(s)}>0,\qquad
 \frac{W_n(s)}{P_{n-1}'(s)}<0.
\]
Since $11s-1<0$, both terms below are negative. Hence
\[
 \frac{11H(s)}{P_{n-1}'(s)}
 =24\frac{W_n(s)}{P_{n-1}'(s)}
   +36(11s-1)\frac{W_{n-1}(s)}{P_{n-1}'(s)}<0.
\]

Let $k=\deg P_{n-1}$. The signs of $P_{n-1}'$ alternate
at the $k$ zeros of $P_{n-1}$, so those of $H$ alternate
as well. This gives $k-1$ zeros of $H$ in the intervening
intervals. At the largest zero $s$ of $P_{n-1}$ we have
$P_{n-1}'(s)>0$, so $H(s)<0<H(0)$. The additional zero
in $(s,0)$ gives $\deg H\ge k$.

Now $\deg W_n=k+1\le1+\deg H$ by~\eqref{eq:deg}.
Since both summands in $P_n=W_n+3xH$ have positive leading
coefficients,
\[
 \deg P_n=\max\{k+1,1+\deg H\}=1+\deg H.
\]
By~\eqref{eq:deg}, $P_n$ has the same degree as $W_n$ for
even $n$ and one more for odd $n$. Hence
\[
 \deg H=\left\lfloor\frac{3n-1}{2}\right\rfloor
 =\begin{cases}
 k=\deg W_n-1,&n\text{ even},\\
 k+1=\deg W_n,&n\text{ odd}.
 \end{cases}
\]
Thus $k\le\deg H\le k+1$, and
the sign criterion gives $P_{n-1}\prec H$.

Finally, at any zero $t$ of $W_n$, we have $t<0$ and
$P_n(t)/W_n'(t)<0$ since $W_n\prec P_n$. Hence
\[
 \frac{H(t)}{W_n'(t)}=\frac{P_n(t)}{3tW_n'(t)}>0.
\]
Since $\deg H\le\deg W_n\le1+\deg H$, the sign criterion
gives $H\prec W_n$.
\end{proof}

\Needspace{6\baselineskip}
Finally, fix $n\ge1$. Give each extension of a wheel embedding
of genus $i$ weight $x^i$. Let $2f$ count the extensions that
preserve the genus and $2g$ those that increase it by one.
For $K_4$ the counts in the proof of Lemma~\ref{lem:common}
give $2f=2+32x$ and $2g=6+24x$.

\Needspace{15\baselineskip}
Each wheel embedding has four extensions. To count them by
the genus of the prism embedding, multiply $g$ by $x$. Thus
\[
 \left\{
 \begin{aligned}
 f+g  &= 4W_n,\\
 f+xg &= P_n.
 \end{aligned}
 \right.
\]
Eliminating $g$ gives $(1-x)f=P_n-4xW_n$, and eliminating
$f$ gives $(1-x)g=4W_n-P_n$.

\begin{corollary}\label{cor:extensions}
For $n\ge1$, we have
\[
 W_n\prec\frac{P_n-4xW_n}{1-x}\prec P_n,\qquad
 \frac{4W_n-P_n}{1-x}\prec\frac{P_n-4xW_n}{1-x}.
\]
Both quotients have only simple negative zeros. Moreover,
\[
 \deg\frac{P_n-4xW_n}{1-x}=\left\lfloor\frac{3n}{2}\right\rfloor,\qquad
 \deg\frac{4W_n-P_n}{1-x}=\left\lfloor\frac{3n-1}{2}\right\rfloor.
\]
\end{corollary}

\begin{proof}
The two quotients are $f$ and $g$, respectively. We use the
two identities at the zeros of $W_n$ and then at those of $f$.

By the proof of Lemma~\ref{lem:common}, each wheel embedding
has at least one and at most four extensions of the same genus.
Thus $0\le W_n\le f\le4W_n$ coefficientwise. Since the
coefficients are nonnegative, $\deg f=\deg W_n=\lfloor3n/2\rfloor$.
Moreover, $f(0)=P_n(0)=1$ and $g(0)=4W_n(0)-f(0)=3$.
Hence $f$ and $g$ have positive leading coefficients and no
nonnegative zeros.

Let $s$ be a zero of $W_n$. Since $s<0$ and $W_n\prec P_n$,
\[
 \frac{f(s)}{W_n'(s)}
 =\frac{P_n(s)}{(1-s)W_n'(s)}<0.
\]
Since the degrees are equal, this gives $W_n\prec f$.

Now let $r$ be a zero of $f$. Then $r<0$ and $W_n(r)/f'(r)>0$
by $W_n\prec f$. The two counting identities give $g(r)=4W_n(r)$
and $P_n(r)=rg(r)$. Hence
\[
 \frac{g(r)}{f'(r)}=4\frac{W_n(r)}{f'(r)}>0,\qquad
 \frac{P_n(r)}{f'(r)}=r\frac{g(r)}{f'(r)}<0.
\]

Thus $g$ alternates in sign at the zeros of $f$, as $f'$ does.
The intervening zeros give $\deg g\ge\deg f-1$. For $n=1$
the example above gives $\deg g=\deg f=1$.
Since $f$ and $xg$ have positive leading coefficients,
\[
 \deg P_n=\deg(f+xg)=\max\{\deg f,1+\deg g\}=1+\deg g.
\]
Consequently $\deg g=\lfloor(3n+1)/2\rfloor-1
=\lfloor(3n-1)/2\rfloor$. In particular,
$\deg g\le\deg f\le\deg P_n=\deg g+1$.
The signs at the zeros of $f$ now give $g\prec f\prec P_n$.
\end{proof}


\begin{thebibliography}{99}
\raggedright\setlength{\itemsep}{1.5pt}
\bibitem{CDM} M. Carr, V. Dhaliwal, and B. Mohar,
Genus polynomials of cubic graphs with non-real roots,
\emph{Ann. Comb.} \textbf{29} (2025), 885--892.
\bibitem{Chen08} Y. Chen, A note on a conjecture of S. Stahl,
\emph{Canad. J. Math.} \textbf{60} (2008), 958--959.
\bibitem{CGM} Y. Chen, J. L. Gross, and T. Mansour,
On the genus distributions of wheels and of related graphs,
\emph{Discrete Math.} \textbf{341} (2018), 934--945.
\bibitem{CL} Y. Chen and Y. Liu, On a conjecture of S. Stahl,
\emph{Canad. J. Math.} \textbf{62} (2010), 1058--1059.
\bibitem{CY} Y. Chen and Y. Yang,
On the asymptotic normality and unimodality of genus distributions of
wheels, \href{https://arxiv.org/abs/2608.05584}{arXiv:2608.05584} (2026).
\bibitem{Fisk} S. Fisk, Polynomials, roots, and interlacing,
\href{https://arxiv.org/abs/math/0612833}{arXiv:math/0612833v2} (2008).
\bibitem{GMTWLC} J. L. Gross, T. Mansour, T. W. Tucker, and D. G. L. Wang,
Combinatorial conjectures that imply local log-concavity of graph genus
polynomials, \emph{European J. Combin.} \textbf{52} (2016), 207--222.
\bibitem{Claws} J. L. Gross, T. Mansour, T. W. Tucker, and D. G. L. Wang,
Iterated claws have real-rooted genus polynomials,
\emph{Ars Math. Contemp.} \textbf{10} (2016), 255--268.
\bibitem{GMTW} J. L. Gross, T. Mansour, T. W. Tucker, and D. G. L. Wang,
Root geometry of polynomial sequences I: Type $(0,1)$,
\emph{J. Math. Anal. Appl.} \textbf{433} (2016), 1261--1289.
\bibitem{GMTWII} J. L. Gross, T. Mansour, T. W. Tucker, and D. G. L. Wang,
Root geometry of polynomial sequences II: Type $(1,0)$,
\emph{J. Math. Anal. Appl.} \textbf{441} (2016), 499--528.
\bibitem{GRT} J. L. Gross, D. P. Robbins, and T. W. Tucker,
Genus distributions for bouquets of circles,
\emph{J. Combin. Theory Ser. B} \textbf{47} (1989), 292--306.
\bibitem{GT} J. L. Gross and T. W. Tucker,
\emph{Topological Graph Theory},
Wiley-Interscience, New York, 1987. Reprinted by Dover, 2001.
\bibitem{LW} L. L. Liu and Y. Wang,
A unified approach to polynomial sequences with only real zeros,
\emph{Adv. in Appl. Math.} \textbf{38} (2007), 542--560.
\bibitem{Mohar} B. Mohar, Strong log-convexity of genus sequences,
\emph{J. Combin. Theory Ser. B} \textbf{178} (2026), 164--179.
\bibitem{PKG} M. I. Poshni, I. F. Khan, and J. L. Gross,
Genus distributions of iterated 3-wheels and 3-prisms,
\emph{Ars Math. Contemp.} \textbf{7} (2014), 423--440.
\bibitem{Stahl} S. Stahl, On the zeros of some genus polynomials,
\emph{Canad. J. Math.} \textbf{49} (1997), 617--640.
Erratum,
\emph{Canad. J. Math.} \textbf{60} (2008), 960.
\end{thebibliography}
\end{document}